\documentclass[11pt,a4paper]{article}
\usepackage[T1]{fontenc}
\usepackage{lmodern}
\usepackage[margin=2.55cm]{geometry}
\usepackage{amsmath,amssymb,amsthm,mathtools}
\usepackage{enumitem,microtype}
\usepackage[hidelinks]{hyperref}
\hypersetup{pdftitle={Nondegeneracy and uniqueness of positive finite-energy solutions of the Lane--Emden system with positive mass},
 pdfauthor={Qing Guo, Yixing Pu},pdfsubject={Nonlinear elliptic systems},
 pdfkeywords={Lane--Emden system, ground state, nondegeneracy, uniqueness, sublinear power}}
\allowdisplaybreaks[2]
\setlist[enumerate]{leftmargin=*,label=\textup{(\roman*)},itemsep=3pt,topsep=5pt}
\numberwithin{equation}{section}
\newtheorem{theorem}{Theorem}[section]
\newtheorem{lemma}[theorem]{Lemma}
\newtheorem{proposition}[theorem]{Proposition}
\newtheorem{corollary}[theorem]{Corollary}
\newcommand{\R}{\mathbb R}
\newcommand{\dd}{\,\mathrm d}
\newcommand{\dm}{\,\mathrm dm}
\newcommand{\cP}{\mathcal P}
\newcommand{\cQ}{\mathcal Q}
\newcommand{\cL}{\mathcal L}
\newcommand{\cX}{\mathcal X}
\newcommand{\cY}{\mathcal Y}
\newcommand{\cD}{\mathcal D}
\newcommand{\cJ}{\mathcal J}
\newcommand{\cB}{\mathcal B}
\newcommand{\ip}[2]{\langle #1,#2\rangle}
\newcommand{\loc}{\mathrm{loc}}
\DeclareMathOperator{\spanof}{span}
\DeclareMathOperator{\Ran}{Ran}
\title{Nondegeneracy and uniqueness of positive finite-energy\\
solutions of the Lane--Emden system with positive mass}
\author{Qing Guo\textsuperscript{1}\qquad Yixing Pu\textsuperscript{2}\\[0.4em]
  \small\textsuperscript{1}College of Science, Minzu University of China\\
  \small Beijing 100081, China\\
  \small\href{mailto:guoqing0117@163.com}{\texttt{guoqing0117@163.com}}\\[0.4em]
  \small\textsuperscript{2}School of Mathematics and Statistics, and\\
  \small Key Laboratory of Nonlinear Analysis \& Applications\\
  \small (Ministry of Education), Central China Normal University\\
  \small\href{mailto:ypu@ccnu.edu.cn}{\texttt{ypu@ccnu.edu.cn}}}
\date{}
\begin{document}
\maketitle
\begin{abstract}
We consider the system
\[
 (-\Delta+1)U=V^p,\qquad (-\Delta+1)V=U^q
 \quad\text{in }\mathbb{R}^N,
\]
where $N\ge1$, $p,q>0$ and
$(N-2)/N<1/(p+1)+1/(q+1)<1$.
We prove that the positive finite-energy solution is unique up to
a common translation and is a ground state. The translation derivatives
span the kernel of the linearized system both in $L^2(\mathbb{R}^N)^2$ and
among bounded distributional solutions. The range of exponents allows
one power to be arbitrarily small. When $0<p<1$, the coefficient
$pV^{p-1}$ grows at infinity. In this case we prove
\[
 0<-\frac{U'(r)}{U(r)}<-p\frac{V'(r)}{V(r)},\qquad
 \lim_{r\to\infty}\frac{U(r)}{V(r)^p}=\frac1{1-p^2},
\]
where $r>0$ is the distance from the common center.
We derive the strict comparison from a radial energy estimate using
spherical harmonics of degree two when $N\ge2$. The comparison gives
the integral inequalities needed to exclude a nonzero radial kernel.
For uniqueness we continue centered solutions through $p=1$ in a
weighted space in which $V$ lies in the interior of the positive cone.
We also obtain a projected inverse for the linearized system.
For $0<p\le1$ the functional obtained by eliminating $V$ has Morse
index one at $U$. At $p=1$ we obtain uniqueness up to translations
and nondegeneracy of the positive $H^2$ solution of
$(-\Delta+1)^2U=U^q$ throughout the $H^2$-subcritical range.
\end{abstract}


\section{Introduction}

Let $A=-\Delta+1$. We study positive solutions of
\begin{equation}\label{eq:LE}
 \begin{cases}
 AU=V^p,\\
 AV=U^q
 \end{cases}
 \qquad\text{in }\R^N .
\end{equation}
The two mass coefficients are equal and have been normalized to one.
Throughout the paper the exponents satisfy
\begin{equation}\label{eq:range}
 N\ge1,\qquad p,q>0,\qquad
 \frac{N-2}{N}<\frac1{p+1}+\frac1{q+1}<1 .
\end{equation}
The left inequality is the Sobolev subcriticality condition for the
system. The right one is equivalent to $pq>1$. Thus one of the two
powers may be arbitrarily small, provided the other is chosen suitably.

For $a>0$ put $r_a=(a+1)/a$ and $F_a(z)=|z|^{a-1}z$, with $F_a(0)=0$.
We call $(u,v)$ a finite-energy solution if
\begin{equation}\label{eq:finite}
 u\in W^{2,r_p}(\R^N)\cap L^{q+1}(\R^N),\qquad
 v\in W^{2,r_q}(\R^N)\cap L^{p+1}(\R^N)
\end{equation}
and $Au=F_p(v)$, $Av=F_q(u)$ in distributions. We use real functions
throughout and omit $\R^N$ in norms and integrals when the domain is clear.
A ground state minimizes
\[
 \mathcal I(u,v)=\int vAu-\frac1{p+1}\int |v|^{p+1}
                          -\frac1{q+1}\int |u|^{q+1}
\]
among all nonzero finite-energy solutions, including sign-changing ones.

For $N\ge3$ and $p,q>1$ in the subcritical range, B.~Sirakov
\cite{Sirakov} proved the existence of a ground state.
D.~Bonheure, E.~Moreira dos Santos and M.~Ramos \cite{BMSR}
treated the full range \eqref{eq:range}, including the case in which
one power is less than one. They proved that a positive ground state
exists and that the components of every ground state have the same
sign. By applying polarization to a minimizer, D.~Bonheure,
E.~Moreira dos Santos and H.~Tavares \cite{BST} showed that both
components of every positive ground state are radially nonincreasing
about a common center.

We ask whether any two positive finite-energy solutions differ by a
common translation and whether the translation derivatives span the
kernel of the linearized system at each such solution. On the diagonal
$p=q=s$, testing the difference of the equations by $U-V$ gives
$U=V$. For the resulting scalar equation $AU=U^s$, M.~K.~Kwong
\cite{Kwong} proved uniqueness of the positive radial solution
decaying at infinity. Radial symmetry then gives uniqueness up to
translations. For a pair $(\phi,\psi)$
in the $H^2\times H^2$ kernel, subtraction gives
\[
             (A+sU^{s-1})(\phi-\psi)=0 .
\]
Thus $\phi=\psi$, and nondegeneracy modulo translations follows from
the scalar kernel formula. S.-M.~Chang, S.~Gustafson, K.~Nakanishi
and T.-P.~Tsai \cite{CGNT} gave a direct proof of this formula.
For unequal powers the two components no longer reduce to a single
scalar profile.

For the massless system $-\Delta U=V^p$, $-\Delta V=U^q$ on the
critical hyperbola $1/(p+1)+1/(q+1)=(N-2)/N$, $N\ge3$,
the positive ground state is unique up to translations and dilations.
This result goes back to X.-J.~Wang \cite{Wang} and to
J.~Hulshof and R.~C.~A.~M.~van der Vorst \cite{HV}.
Y.~Guo, Y.~Hu, S.~Peng and T.~Yuan \cite{GHPY} extended this
classification to all positive classical solutions in $\R^N$.
R.~L.~Frank, S.~Kim and A.~Pistoia \cite{FKP} proved that the
derivatives with respect to these $N+1$ parameters span the linearized
kernel at a ground state in the natural homogeneous Sobolev spaces.
In \eqref{eq:LE} a dilation changes the mass coefficient. The
derivative with respect to scale therefore solves an inhomogeneous
equation, and one must exclude a radial kernel by a different argument.

For $p,q>1$, Y.~An, J.-L.~Chern and J.~Shi \cite{ACS} proved
uniqueness up to translation for positive solutions of \eqref{eq:LE}
on the line that tend to zero at both ends. In dimensions $N\ge2$,
D.~Cassani and G.~Romani \cite{CR}
proved uniqueness up to a common translation and nondegeneracy of
all positive $H^1\times H^1$ weak solutions in the subcritical range
with $p,q>1$. Every positive finite-energy solution in this range
decays exponentially and belongs to their class. In our notation
their two exponents are $p+1$ and $q+1$. Both must exceed two, so
their theorem does not cover a linear or sublinear power.

To see where the restriction $p>1$ enters their proof, consider
the comparison of integrals over balls. For a positive radial finite-energy solution
$(U,V)$, let $B_r$ be the ball of radius $r$ about the common center and set
\[
 c=\frac{\int V^{p+1}}{\int UV},\qquad
 G_U(r)=\int_{B_r}(U^{q+1}-cUV),\qquad
 G_V(r)=\int_{B_r}(V^{p+1}-cUV).
\]
In proving positivity of both integrals, the authors consider
an interior minimum of $G_V$ at which
$G_V\le G_U$. At this radius $G_V'=0$ and $G_V''\ge0$ give
$(V^p/U)'\ge0$, where primes denote radial derivatives. For $p>1$
and $V'<0$ this implies
\[
 -\frac{U'}U\ge -p\frac{V'}V>-\frac{V'}V .
\]
Since $G_U-G_V=|\partial B_r|(U'V-UV')$ by the radial equations,
we obtain $G_V>G_U$, a contradiction. The last strict inequality
between the logarithmic derivatives becomes an equality for $p=1$
and is reversed for $0<p<1$. For $0<p\le1$ we prove directly that
$(V^p/U)'<0$ at every positive radius, which excludes such a minimum.
For $p<1$ a further difficulty is that $pV^{p-1}$ grows at infinity.
The linearization then fails to define a bounded map from
$H^2\times H^2$ to $L^2\times L^2$.

For $0<p<1$ the precise range of the other power in \eqref{eq:range} is
\[
 \begin{cases}
 q>1/p,& (N-2)p\le2,\\[2pt]
 \displaystyle\frac1p<q<\frac{N+2+2p}{(N-2)p-2},&(N-2)p>2.
 \end{cases}
\]
Neither power is required to be close to one. The restriction $pq>1$
is necessary for the existence of a positive finite-energy solution.
For positive classical solutions tending to zero at infinity, both
inequalities in \eqref{eq:range} are necessary.

\subsection{Main results}

For a positive finite-energy solution write
\begin{equation}\label{eq:lin}
 P=pV^{p-1},\qquad Q=qU^{q-1},\qquad
 \cL(\phi,\psi)=(A\phi-P\psi,A\psi-Q\phi).
\end{equation}
The coefficients are locally smooth even when one grows at infinity.
We interpret the kernel equations in distributions.

\begin{theorem}\label{thm:main}
Assume \eqref{eq:range}.
\begin{enumerate}
\item Every positive finite-energy solution $(U,V)$ of \eqref{eq:LE}
is smooth and strictly decreasing in the distance from a common center.
For each of the classes
\[
 L^2\times L^2,\qquad L^{q+1}\times L^{p+1},\qquad
 L^\infty\times L^\infty ,
\]
the distributional kernel of $\cL$ is
\begin{equation}\label{eq:span}
 \mathcal Z=\spanof\{(\partial_j U,\partial_j V):1\le j\le N\}.
\end{equation}
The same holds in $H^2\times H^2$. In particular, the radial kernel is trivial.
\item There is exactly one positive finite-energy solution of
\eqref{eq:LE} up to a common translation. It is a ground state.
\end{enumerate}
\end{theorem}

In dimension one, radial functions are even functions about the chosen
center. The finite-energy assumption excludes, for instance, the
constant solution $(1,1)$.

The following estimate is the main step in treating a sublinear power.
Here $r$ denotes the distance from the common center.

\begin{theorem}\label{thm:slope}
Suppose that \eqref{eq:range} holds and $0<p<1$. Every positive
finite-energy solution satisfies
\begin{equation}\label{eq:slope}
           0<-\frac{U'(r)}{U(r)}<-p\frac{V'(r)}{V(r)}
           \qquad (r>0).
\end{equation}
In particular, $U/V^p$ is strictly increasing. There is a constant
$c_V>0$ such that
\begin{equation}\label{eq:tailresult}
 \lim_{r\to\infty}r^{(N-1)/2} e^r V(r)=c_V,\qquad
 \lim_{r\to\infty}\frac{U(r)}{V(r)^p}=\frac1{1-p^2}.
\end{equation}
If instead $0<q<1$, the same conclusions hold after interchanging
$(U,p)$ and $(V,q)$.
\end{theorem}

The kernel classification requires no weighted decay assumption on
$(\phi,\psi)$. To solve
$\cL(\phi,\psi)=(F,G)$ for $p<1$, we use a weight on $G$ and $A\psi$
to control the product $P\psi$. Order the exponents so that $p\le q$
and define
\begin{equation}\label{eq:spaces}
 \begin{gathered}
 w=1\quad\text{if }p\ge1,\qquad w=V^{p-1}\quad\text{if }p<1,\\
 L^2_w=\{G:wG\in L^2\},\qquad
 \cY_w=L^2\times L^2_w,\qquad
 \cX_w=\{(\phi,\psi)\in H^2\times H^2:A\psi\in L^2_w\}.
 \end{gathered}
\end{equation}
We use the norms $\|(F,G)\|_{\cY_w}=\|F\|_2+\|wG\|_2$ and
$\|(\phi,\psi)\|_{\cX_w}=\|(A\phi,A\psi)\|_{\cY_w}$.
If $p<1$ and the solution is centered at zero, \eqref{eq:tailresult}
gives an equivalent weight independent of the profile,
\[
 w_0(x)=(1+|x|)^{(N-1)(1-p)/2}e^{(1-p)|x|},\qquad
                 c w_0(x)\le w(x)\le C w_0(x).
\]

\begin{theorem}\label{thm:inverse}
Under \eqref{eq:range}, let $p\le q$ and let $(U,V)$ be a positive
finite-energy solution. Then $\cL:\cX_w\to\cY_w$ is Fredholm of index
zero with kernel $\mathcal Z$. Its range consists of the data satisfying
\begin{equation}\label{eq:compat}
 \int (F\partial_jV+G\partial_jU)=0,\qquad 1\le j\le N.
\end{equation}
On every closed complement $X_0$ of $\mathcal Z$ in $\cX_w$ one has
\[
 \|(\phi,\psi)\|_{\cX_w}\le C\|\cL(\phi,\psi)\|_{\cY_w},
 \qquad (\phi,\psi)\in X_0 .
\]
The constant may depend on the solution and on $X_0$.
\end{theorem}

At $p=1$ the first equation gives $V=AU$. The second equation becomes
a fourth-order equation with a fixed ratio of coefficients.

\begin{corollary}\label{cor:fourth}
Let $q>1$, with $q<(N+4)/(N-4)$ if $N\ge5$.
The equation
\begin{equation}\label{eq:fourth}
             \Delta^2U-2\Delta U+U=U^q\quad\text{in }\R^N
\end{equation}
has exactly one positive $H^2$ solution up to translations. It is a
ground state. Its real linearization satisfies
\[
 \ker_{H^4}(A^2-qU^{q-1})=\spanof\{\partial_jU:1\le j\le N\}.
\]
The same description holds for distributional solutions of the
linearized equation in $L^{q+1}$ or $L^\infty$.
\end{corollary}

For $q$ as in Corollary~\ref{cor:fourth}, consider the mixed dispersion
equation $\gamma\Delta^2u-\beta\Delta u+\alpha u=|u|^{q-1}u$ with
$\alpha,\beta,\gamma>0$. Setting
$u(x)=\alpha^{1/(q-1)}w(\sqrt{\alpha/\beta}\,x)$ gives
\[
 \delta\Delta^2w-\Delta w+w=|w|^{q-1}w,\qquad
 \delta=\frac{\gamma\alpha}{\beta^2}.
\]
For $\beta\ge2\sqrt{\gamma\alpha}$, the linear operator factors into
two second-order operators with positive masses. D.~Bonheure and
R.~Nascimento \cite{BN} proved existence and sign properties of ground
states in this range. D.~Bonheure, J.-B.~Cast\'eras,
E.~Moreira dos Santos and R.~Nascimento \cite{BCSN} asked whether
the positive ground state is unique up to translations and
nondegenerate throughout this range. They proved nondegeneracy on the line.
For $N\ge2$ and $1<q<1+4/N$, they established both properties for
sufficiently small $\delta>0$.

For small $\delta>0$, W.~Choi, Y.~Hong and J.~Seok \cite{CHS}
proved that ground states are nondegenerate and unique up to
translations and phase shifts. Their result covers $q=2k+1$,
$k=1,2,\ldots$, in dimensions one and two, and $q=3$ in dimension
three. X.~Luo, Z.~Tang and L.~Wang \cite{LTW} studied nondegeneracy
and the asymptotic behavior of ground states in the same
small-dispersion regime.

Equation \eqref{eq:fourth} corresponds to $\beta=2\sqrt{\gamma\alpha}$,
or $\delta=1/4$, where the two factors coincide. For $N\ge2$,
the existence of a positive radial solution also follows from the
work of D.~Cassani, Z.~Liu, G.~Romani and A.~Tarsia \cite{CLRT}.
In their notation we take $f(t)=(\max\{t,0\})^q$ and
$(\gamma,\gamma_0)=(2,1)$. The solution they obtain minimizes the
energy among nonzero radial solutions of the equation with this
truncated nonlinearity.
Corollary~\ref{cor:fourth} settles the equality case of the question
in \cite{BCSN} for the full $H^2$-subcritical range. It gives
uniqueness among all positive $H^2$ solutions and determines the
full linearized kernel.

\subsection{Comparison and continuation}

For $N\ge2$ the translation derivatives lie in the first spherical
harmonics. Testing the two equations for each higher degree against
$-V'$ and $-U'$, respectively, gives a comparison principle.
We apply it in degree two to the mixed second derivatives of
$\log U$ and $\log V$ to obtain
\[
 \left(-\frac{U'}{rU}\right)'\le0,\qquad
 \left(-\frac{V'}{rV}\right)'\le0 .
\]
These inequalities bound the radial energy by a boundary expression
in $U,V,U',V'$. In dimension one the energy vanishes identically.
The resulting estimate excludes a positive maximum of
$r^{N-1}UV(-U'/U+pV'/V)$ and proves \eqref{eq:slope}.

We use the radial integral operators introduced in \cite{CR}.
For $0<p<1$, \eqref{eq:slope} gives both
$(U/V)'>0$ and $(V^p/U)'<0$. The radial equations then yield, for
every ball $B$ centered at the common maximum,
\[
 \frac{\int_B U^{q+1}}{\int U^{q+1}}
 \ge\frac{\int_B V^{p+1}}{\int V^{p+1}}
 >\frac{\int_B UV}{\int UV}.
\]
Differentiation under spatial dilations produces the terms containing
$UV$ in the spectral estimate. This yields a strict radial spectral
gap without a variational hypothesis on the solution.

For uniqueness we continue centered solutions from equal powers.
The continuation argument in \cite{CR} uses the map
$v\mapsto(v_+)^p$ in the uniform norm, where $v_+=\max\{v,0\}$.
For $p\le1$ the scalar function $t\mapsto(t_+)^p$ is not differentiable
at zero. Since $V$ tends to zero at infinity, every uniform neighborhood
of $V$ contains functions that vanish on an open set.
To continue through $p=1$, we take
$V$ as the unknown and measure perturbations relative to
$(1+r)^{-(N-1)/2}e^{-r}$. In this norm $V$ lies in the interior of
the positive cone, so we can use $v^p$ for all nearby $v$.

\subsection{Concentration and the relative Morse index}

The nondegeneracy of the limiting ground state enters the study of
positive solutions of
\[
 -\varepsilon^2\Delta u+a(x)u=v^p,\qquad
 -\varepsilon^2\Delta v+a(x)v=u^q
 \quad\text{in }\R^N
\]
as $\varepsilon\to0$. For a class of superlinear Hamiltonian systems,
M.~Ramos and H.~Tavares \cite{RT} constructed solutions concentrating at
prescribed local minima of the potential, allowing degenerate minima.
The survey \cite{BST} identified uniqueness for the
limiting system as a difficulty in the study of concentration.

Suppose $N\ge2$ and $p,q>1$ satisfy \eqref{eq:range}. Let
$a\in C_b^4(\R^N)$ be uniformly positive and let $x_1,\ldots,x_k$
be distinct nondegenerate critical points of $a$. For sufficiently
small $\varepsilon>0$, Q.~Guo \cite{Guo}
constructed positive solutions concentrating at these points and
proved that their relative Morse index is
\[
             k+\sum_{i=1}^k\operatorname{ind}D^2a(x_i),
\]
where $\operatorname{ind}$ counts negative eigenvalues with multiplicity.

At the $i$th peak the limiting system has constant mass $b=a(x_i)$.
In \cite{Guo} the nondegeneracy of the limiting ground state follows
from the result of D.~Cassani and G.~Romani \cite{CR}. This ground state
decays exponentially and hence satisfies \eqref{eq:finite} by elliptic estimates.
Theorem~\ref{thm:main}\textup{(i)} gives the same kernel identity for
every $b>0$ throughout \eqref{eq:range}. Indeed, for the positive
ground state $(U,V)$ of \eqref{eq:LE}, set
\[
 S_b(\phi,\psi)(x)=
 \left(b^{\frac{p+1}{pq-1}}\phi(\sqrt b\,x),
       b^{\frac{q+1}{pq-1}}\psi(\sqrt b\,x)\right),
 \qquad (U_b,V_b)=S_b(U,V).
\]
If $\cL_b$ denotes the linearization at $(U_b,V_b)$ with $A$ replaced
by $-\Delta+b$, then $\cL_b S_b=bS_b\cL$ in distributions.
Since $S_b$ is an isomorphism of $H^2\times H^2$ and
$\partial_j(U_b,V_b)=\sqrt b\,S_b(\partial_jU,\partial_jV)$, we obtain
\[
 \ker_{H^2\times H^2}\cL_b
 =\spanof\{(\partial_jU_b,\partial_jV_b):1\le j\le N\}.
\]
Thus the relative Morse index formula for $p,q>1$ requires no
additional nondegeneracy assumption on the limiting ground state.
The nondegeneracy of the critical points of $a$ remains a hypothesis
on the potential. The extension to a sublinear power here concerns
the limiting system alone.

Uniqueness also identifies the limits of the rescaled solutions
in \cite{Guo}. Each such limit solves the constant-mass system for
some $b>0$ and decays exponentially. Applying $S_b^{-1}$ gives a
positive solution in the class \eqref{eq:finite}. By
Theorem~\ref{thm:main}\textup{(ii)}, the original limit is therefore
a common translate of $(U_b,V_b)$.

\medskip
\noindent
Section~2 gives a variational characterization of ground states and
establishes decay and symmetry. In Section~3 we estimate the radial
energy and compare the two components. Section~4 proves nondegeneracy
by classifying the nonradial modes and establishing a strict radial
spectral gap. In Section~5 we determine the precise decay for a
sublinear power and prove uniqueness by continuation. In Section~6
we construct the projected inverse, prove radial isolation, compute
the Morse index of the reduced functional and treat the fourth-order
equation.

\section{Ground states, decay and symmetry}

The resolvent $R=A^{-1}$ is convolution with
\begin{equation}\label{eq:kernelK}
 K(x)=\int_0^\infty (4\pi s)^{-N/2}
              \exp\left(-s-\frac{|x|^2}{4s}\right)\dd s .
\end{equation}
Indeed the Fourier transform of this kernel is $(1+|\xi|^2)^{-1}$.
In particular $K$ is positive, strictly decreasing in $|x|$ and of
integral one. We use the $L^j$ elliptic estimate
$\|Rh\|_{W^{2,j}}\le C_j\|h\|_j$ for $1<j<\infty$. It follows from
the Calder\'on--Zygmund estimate for the Laplacian and
$\|Rh\|_j\le\|h\|_j$. The Fourier multiplier also gives uniqueness
of the inverse in tempered distributions.

For $0\le t<1$ we have $\mathcal K_t=e^{t|\cdot|}K\in L^1$.
To see this, fix $t^2<\gamma<1$ and use
$t|x|\le\gamma|x|^2/(4s)+t^2s/\gamma$ in \eqref{eq:kernelK}.
Consequently, for $1\le j\le\infty$,
\begin{equation}\label{eq:weighted}
 \|e^{t|\cdot|}Rh\|_j\le\|\mathcal K_t\|_1\|e^{t|\cdot|}h\|_j .
\end{equation}
The bound with $-t$ in place of $t$ on both sides and the same constant
follows from the same triangle inequality.

\subsection{The variational problem}

The two strict inequalities in \eqref{eq:range} give
\begin{equation}\label{eq:sob}
 0<\frac1{r_p}-\frac1{q+1}<\frac2N .
\end{equation}
Thus $W^{2,r_p}\hookrightarrow L^{q+1}$, with compactness on bounded
sets. Define
\begin{equation}\label{eq:action}
 \cJ(u)=\frac1{r_p}\int |Au|^{r_p}-\frac1{q+1}\int |u|^{q+1},
 \qquad u\in W^{2,r_p}.
\end{equation}

\begin{proposition}\label{prop:ground}
Critical points of $\cJ$ correspond to finite-energy solutions by
$v=F_{1/p}(Au)$, and the actions agree. Positive ground states exist.
The first component of every ground state attains
\begin{equation}\label{eq:best}
 S=\inf_{0\ne u\in W^{2,r_p}}\frac{\|Au\|_{r_p}}{\|u\|_{q+1}} .
\end{equation}
\end{proposition}

\begin{proof}
We give a direct proof of the variational characterization
in \cite{BMSR,BST}.
Both powers in \eqref{eq:action} are greater than one, so $\cJ$ is $C^1$.
For a critical point $u$, $v=F_{1/p}(Au)\in L^{p+1}$ and $Av=F_q(u)$
in distributions. Hence $v=R(F_q(u))\in W^{2,r_q}$. Conversely a
solution satisfies $\int vAh=\int F_q(u)h$ first for smooth compactly
supported $h$, then for $h\in W^{2,r_p}$ by density and \eqref{eq:sob}.
As $vAu=|Au|^{r_p}=|v|^{p+1}$, the actions coincide.

For completeness, $S^{-1}$ is the norm of $R:L^{r_p}\to L^{q+1}$.
Positivity and the Riesz rearrangement inequality allow a maximizing
sequence of nonnegative radial nonincreasing functions $f_n$ of unit
$L^{r_p}$ norm. Indeed, in the dual pairing $\int gRf_n$ we may
rearrange $|g|$ and $|f_n|$ simultaneously since $K$ is radial
decreasing. The functions $u_n=Rf_n$ are radial nonincreasing, as
is seen by writing both factors as integrals of indicators of balls.
The bound $\|u_n\|_{r_p}\le1$ gives
\[
 u_n(r)\le |B_1|^{-1/r_p}r^{-N/r_p},\qquad
 \int_{|x|>L}u_n^{q+1}\le C L^{-N(q+1-r_p)/r_p}.
\]
By local compactness a subsequence converges strongly in $L^{q+1}$
and weakly in $W^{2,r_p}$ to an optimizer $u$. The weak limit of
$f_n$ is $Au\ge0$. Thus $u>0$ almost everywhere.
Multiplying the optimizer by the unique positive constant for which
$\int |Au|^{r_p}=\int |u|^{q+1}$ gives a critical point by the
Euler equation of the quotient. Its second component is positive by
the integral representation. On every nonzero solution, writing
$M=\int |Au|^{r_p}=\int |u|^{q+1}$ and
$\delta=1/r_p-1/(q+1)$, we have
\[
       \cJ(u)=\delta M,\qquad
       \|Au\|_{r_p}/\|u\|_{q+1}=M^\delta .
\]
Since $\delta>0$, the two minimizations give the same solutions after
this normalization.
\end{proof}

\subsection{Regularity and exponential estimates}

We now order the components so that $p\le q$. Thus $q>1$ and
$\tau=\min\{p,1\}$ satisfies $\tau q>1$. Write $C_0(\R^N)$ for the
continuous functions vanishing at infinity.

\begin{lemma}\label{lem:decay}
Every finite-energy solution belongs to $C_0(\R^N)^2$ and is locally
$C^2$. Positive solutions are smooth. For a solution of the signed system
in $C_0(\R^N)^2$ and $0<\kappa<1$ we have
\begin{equation}\label{eq:exp}
 |u|+|\nabla u|\le C_\kappa e^{-\tau\kappa |x|},\qquad
 |v|+|\nabla v|\le C_\kappa e^{-\kappa |x|}.
\end{equation}
The constants are uniform for uniformly bounded families with uniformly
small tails and ordered exponents in a compact subset of \eqref{eq:range}.
For a fixed positive solution and any $\epsilon>0$,
\begin{equation}\label{eq:lower}
 V(x)\ge c_\epsilon e^{-(1+\epsilon)|x|}.
\end{equation}
\end{lemma}

\begin{proof}
We detail the integrability argument because one power can exceed the
scalar Sobolev exponent. Start with $x_0=1/(q+1)$, $y_0=1/(p+1)$
and set $\eta=2/N-1+x_0+y_0>0$.
Given $u\in L^{1/x_j}$ and $v\in L^{1/y_j}$, apply the resolvent
estimate to the equations and take
\[
 x_{j+1}=p y_j-\frac2N+\frac{\eta}{2},\qquad
 y_{j+1}=q x_j-\frac2N+\frac{\eta}{2}
\]
as long as both numbers are positive. The Sobolev embeddings apply
since $0<\eta<2/N$ and $p y_j,q x_j<1$.
For $\delta x_j=x_j-x_{j+1}$ and $\delta y_j=y_j-y_{j+1}$ we have
\[
 \delta x_0=\delta y_0=\eta/2,\qquad
 \delta x_{j+1}=p\,\delta y_j,\quad
 \delta y_{j+1}=q\,\delta x_j .
\]
Since $pq>1$, one of the proposed reciprocal exponents becomes
nonpositive after finitely many steps. If $x_{j+1}\le0$, for instance,
\[
  p y_j\le\frac2N-\frac{\eta}{2},\qquad
  F_p(v)\in L^{1/(p y_j)},\qquad u\in L^\infty .
\]
Then $F_q(u)$ belongs to $L^\ell$ for all sufficiently large $\ell$ by
the initial integrability of $u$, so $v$ is bounded too.
The case $y_{j+1}\le0$ follows by reversing the roles of $u$ and $v$.
Both components therefore belong to $W^{2,j}$ for all sufficiently
large finite $j$. Uniform continuity and \eqref{eq:finite} imply
vanishing at infinity. Local regularity follows by interior estimates,
since the signed powers are locally H\"older continuous. For a positive
solution the convolution formulas give strict positivity everywhere,
so the local bootstrap gives smoothness.

For the decay estimate put $s=1/\tau$.
Kato's inequality and convexity give in distributions
\[
 A|u|^s\le(1-s)|u|^s+s|u|^{s-1}|v|^p,\qquad A|v|\le |u|^q.
\]
For example, regularize $|u|^s$ by $(u^2+\epsilon^2)^{s/2}$.
The term containing the second derivative of this convex function
multiplies $-|\nabla u|^2$ and may be dropped before passing to the limit.
If $p<1$, Young's inequality bounds the first right hand side by $|v|$
because $ps=1$. If $p\ge1$, the same bound holds wherever $|v|\le1$.
Choose $M$ with $M(1-\kappa^2)>1$. Since $q>s$, outside a sufficiently
large ball
\[
 W=|u|^s+M|v|,\qquad
 AW\le |v|+M|u|^q\le(1-\kappa^2)W .
\]
The function $Ce^{-\kappa |x|}$ is a supersolution of
$(-\Delta+\kappa^2)W\le0$ there. Comparison on annuli, adding an
arbitrarily small positive constant on the outer boundary, proves
the bounds for the functions. Unit-ball interior estimates give the
gradient bounds since $p\ge\tau$ and $\tau q>1$.
All choices are uniform as stated, since $q-s$ has a positive lower
bound on the indicated compact set.
Finally $AV>0$ and $A(e^{-(1+\epsilon)|x|})<0$ sufficiently far out.
Exterior comparison gives \eqref{eq:lower}.
\end{proof}

We record why the two boundaries in \eqref{eq:range} arise.
If $pq<1$ and a positive finite-energy solution exists, take its two
essential infima $m_U,m_V$ on any unit ball. Integrating the two
convolution formulas over that ball shows that both infima are positive
and
\[
 m_U\ge c m_V^p,\qquad m_V\ge c m_U^q,\qquad
 m_U^{1-pq}\ge c^{p+1},\qquad c=|B_1|K(2)>0.
\]
This contradicts $U\in L^{q+1}$. If $pq=1$, strict Jensen inequalities
for the probability kernel $K$ give
\[
       \|U\|_{q+1}<\|V\|_{p+1}^p,\qquad
       \|V\|_{p+1}<\|U\|_{q+1}^q,
\]
again impossible. For positive classical solutions vanishing at infinity
the same ball argument applies when $pq<1$, and at $pq=1$ one uses the
strict inequalities for the suprema at maximum points.
If $pq>1$, the comparison proving \eqref{eq:exp} requires only
vanishing at infinity and applies to these classical solutions even
without the subcriticality assumption.
Set $M_0=\int U^{q+1}=\int V^{p+1}=\int(\nabla U\cdot\nabla V+UV)$.
Testing by $x\cdot\nabla V$ and $x\cdot\nabla U$, respectively, and
adding yields
\[
 (N-2)\int\nabla U\cdot\nabla V+N\int UV
 =N\left(\frac1{p+1}+\frac1{q+1}\right)M_0 .
\]
Indeed the differentiated gradient terms sum to
$2\nabla U\cdot\nabla V+x\cdot\nabla(\nabla U\cdot\nabla V)$
after integration by parts. All boundary terms vanish by \eqref{eq:exp}.
The strict lower bound in \eqref{eq:range} follows from $\int UV>0$.

\subsection{A common center}

J.~Busca and B.~Sirakov \cite{BS} used the method of moving planes to
prove symmetry for cooperative elliptic systems in the whole space.
L.~Ma and D.~Chen \cite{MC} applied the method in integral form
to systems with Bessel kernels. Here we need symmetry for every
positive finite-energy solution, including when $p<1$. In that case
the difference quotient of $v^p$ can grow at infinity. We compensate
for this growth by using the decay of $U^{q-1}$ in the other equation.

Fix
\begin{equation}\label{eq:sigma}
 \max\{0,1-p\}<\sigma<\min\{1,\tau(q-1)\}.
\end{equation}
This interval is nonempty by $\tau q>1$. For a fixed positive solution
\eqref{eq:exp} and \eqref{eq:lower} imply, with $c>0$,
\begin{equation}\label{eq:weight}
       e^{-\sigma |x|}P(x)+e^{\sigma |x|}Q(x)\le C e^{-c|x|}.
\end{equation}

\begin{lemma}\label{lem:center}
The components of any positive finite-energy solution are radially
symmetric and strictly decreasing about the same point.
\end{lemma}

\begin{proof}
For a plane $x_1=\lambda$ write $x^\lambda$ for the reflection of $x$,
$\Sigma_\lambda=\{x_1<\lambda\}$ and $U_\lambda(x)=U(x^\lambda)$,
with the same convention for $V$. Set $h=(U-U_\lambda)_+$ and
$k=(V-V_\lambda)_+$ on $\Sigma_\lambda$ and extend them by zero.
The estimate
\begin{equation}\label{eq:secant}
 t^p-s^p\le \max\{1,p\}t^{p-1}(t-s),\qquad 0\le s<t ,
\end{equation}
uses $(s/t)^p\ge s/t$ for $p<1$. In particular the coefficient is
evaluated at the larger of the two values. For $x\in\Sigma_\lambda$,
\[
 U(x)-U_\lambda(x)=\int_{\Sigma_\lambda}
 [K(x-y)-K(x^\lambda-y)](V(y)^p-V_\lambda(y)^p)\dd y.
\]
The kernel difference is strictly positive. Keeping only the positive
part of the source and doing the same for $V$ gives
$h\le C R(Pk)$ and $k\le R(Qh)$.
For $D\subset\R^N$ and $H\ge0$ let
$m(D,H)=\sup_x\int_D \mathcal K_\sigma(x-y)H(y)\dd y$.
By \eqref{eq:exp}, $\|e^{\sigma|\cdot|}k\|_\infty<\infty$, and
\begin{align*}
 \|h\|_\infty&\le C m(\{k>0\},e^{-\sigma|\cdot|}P)
                             \|e^{\sigma|\cdot|}k\|_\infty,\\
 \|e^{\sigma|\cdot|}k\|_\infty&\le
           m(\{h>0\},e^{\sigma|\cdot|}Q)\|h\|_\infty .
\end{align*}
For either multiplier in \eqref{eq:weight}, the contribution from
outside a large ball is uniformly small. Inside this ball the integral
is uniformly small on sets of small measure by absolute continuity of
the integral of $\mathcal K_\sigma$ and translation invariance of Lebesgue measure.
Thus $h=k=0$ for $\lambda$ sufficiently negative.

Set
\[
 \lambda_*=\sup\{t: U\le U_\lambda,\ V\le V_\lambda
       \text{ in }\Sigma_\lambda\text{ for every }\lambda\le t\}.
\]
This number is finite by decay,
and continuity gives both comparisons at $\lambda_*$. Unless both are
equalities, the two integral identities give strict inequalities in the
open half-space. As $\lambda$ decreases to $\lambda_*$ from above, the
two positive sets in any fixed ball would then have measure tending to
zero. The estimates would allow a further move, a contradiction.

At any earlier position both comparisons are strict, since two distinct
parallel planes of symmetry would imply periodicity. Applying this
argument along the coordinate axes gives a unique common maximum.
The symmetry plane for every direction must contain that point.
\end{proof}

\section{Comparison of the two components}

When $0<p<1$, even if $U/V$ is increasing, the factor $V^{1-p}$
in $U/V^p=(U/V)V^{1-p}$ is decreasing. To prove that $U/V^p$
is strictly increasing, we derive \eqref{eq:slope} from an upper
bound on the radial energy. In dimensions $N\ge2$ the bound follows
from a comparison in the spherical harmonics of degree two. On the
line the energy vanishes identically.

\subsection{Comparison with the translation derivatives}

Translate the common center to the origin and write $r=|x|$,
$B=(N-1)/r$, $\mathrm dm=r^{N-1}\dd r$.
For $N\ge2$ let $\lambda_\ell=\ell(\ell+N-2)$ be the eigenvalues
of $-\Delta_{\mathbb S^{N-1}}$ and set
\[
 A_\ell=-\frac{\mathrm d^2}{\mathrm d r^2}
        -B\frac{\mathrm d}{\mathrm d r}+1+\frac{\lambda_\ell}{r^2}.
\]
For $N=1$ we use only $A_0$ and $A_1$, both with $\lambda_\ell=0$,
for the even and odd parts on the half-line, respectively.
Differentiating the radial equations gives
\begin{equation}\label{eq:trans}
 u_1=-U',\qquad v_1=-V',\qquad A_1u_1=Pv_1,\qquad A_1v_1=Qu_1 .
\end{equation}
Both functions are nonnegative and nonzero. The strong maximum
principle on intervals away from zero gives $u_1,v_1>0$ for $r>0$.
Strict radial decrease and $\int K=1$ imply
$U(0)<V(0)^p$ and $V(0)<U(0)^q$. Taylor expansion therefore gives
\begin{equation}\label{eq:origin}
 u_1(r)=\frac{V(0)^p-U(0)}{N}r+O(r^3),\qquad
 v_1(r)=\frac{U(0)^q-V(0)}{N}r+O(r^3).
\end{equation}

\begin{lemma}\label{lem:angular}
Let $\ell\ge1$ be a degree as above. Suppose $h,k\ge0$ are continuous
on $(0,\infty)$, are $O(r)$ at zero, belong to $L^2(\mathrm dm)$ and satisfy
\[
               A_\ell h\le Pk,\qquad A_\ell k\le Qh
\]
in distributions on $(0,\infty)$. If $\ell\ge2$, then $h=k=0$.
If $\ell=1$, both inequalities are equalities.
\end{lemma}

\begin{proof}
Write $D_1=Pk-A_\ell h$, $D_2=Qh-A_\ell k$. These positive distributions
are locally finite measures. Take a smooth cutoff $0\le\chi\le1$,
supported in $(\epsilon,2L)$ and equal to one on $(2\epsilon,L)$.
Use the radial measure in the tests and set
$C_\chi f=-2\chi'f'-(\chi''+B\chi')f$.
By \eqref{eq:trans},
\begin{align*}
 0&\le \int\chi r^{N-1}v_1\dd D_1+\int\chi r^{N-1}u_1\dd D_2\\
  &=-(\lambda_\ell-\lambda_1)
        \int\chi\frac{hv_1+ku_1}{r^2}\dm
       -\int (h C_\chi v_1+k C_\chi u_1)\dm .
\end{align*}
In particular the terms with $P,Q$ cancel before removing the cutoff.
Choose derivatives of orders $j=1,2$ bounded by $C\epsilon^{-j}$
at the inner end and $CL^{-j}$ at the outer end.
By \eqref{eq:origin} the inner error is $O(\epsilon^N)$.
The outer error tends to zero by Cauchy--Schwarz, since $u_1,v_1$
and their derivatives decay exponentially by \eqref{eq:exp} and
the equations. This forces $h=k=0$ if $\lambda_\ell>\lambda_1$.
For $\ell=1$ the two nonnegative pairings tend to zero. Since $\chi$
is eventually one on every compact subinterval and $u_1,v_1$ are
positive there, both measures vanish.
\end{proof}

\subsection{Logarithmic derivatives and the radial energy}

Introduce the logarithmic derivatives and the ratios of the sources
to the corresponding solutions,
\begin{equation}\label{eq:ab}
 a=-\frac{U'}U,\qquad b=-\frac{V'}V,\qquad
 f=\frac{V^p}{U},\qquad g=\frac{U^q}{V}.
\end{equation}
These functions are positive for $r>0$. The radial equations give
\begin{equation}\label{eq:ric}
 \begin{aligned}
 a'&=a^2-Ba+f-1,& b'&=b^2-Bb+g-1,\\
 f'&=f(a-pb),& g'&=g(b-qa).
 \end{aligned}
\end{equation}
In particular $a$ and $b$ are bounded, with
\begin{equation}\label{eq:btail}
                \limsup_{r\to\infty}\max\{a(r),b(r)\}\le1 .
\end{equation}
Indeed, for $\epsilon>0$ and all sufficiently large $r$,
$t^2-Bt-1\ge c_\epsilon t^2$ for $t\ge1+\epsilon$.
Reaching this threshold would force blow-up at a finite radius.

\begin{lemma}\label{lem:log}
If $N\ge2$, the functions $a/r$ and $b/r$ are nonincreasing on $(0,\infty)$.
\end{lemma}

\begin{proof}
Define
\[
 H_U=U''-\frac{U'}r-\frac{(U')^2}U=U\left(\frac ar-a'\right),
 \qquad
 H_V=V''-\frac{V'}r-\frac{(V')^2}V=V\left(\frac br-b'\right).
\]
For $i\ne j$ let $\omega=x/r$. Then
$U\partial_{ij}\log U=H_U\omega_i\omega_j$, and $\omega_i\omega_j$
is a spherical harmonic of degree two. To compute its equation, put
$u=\log U$ and $v=\log V$. Since $-\Delta u=f-1+|\nabla u|^2$,
\begin{align*}
 A(U\partial_{ij}u)
 &= V^p\partial_{ij}u-U\Delta\partial_{ij}u
                         -2U\nabla u\cdot\nabla\partial_{ij}u\\
 &=pV^p\partial_{ij}v
   +V^p(p\partial_i v-\partial_i u)(p\partial_j v-\partial_j u)
   +2U\sum_k\partial_{ik}u\,\partial_{jk}u .
\end{align*}
The Hessian of $u$ has radial eigenvalue $-a'$ and tangential
eigenvalue $-a/r$. Thus the last sum is
$((a')^2-a^2/r^2)\omega_i\omega_j$. Extracting the degree-two
coefficient and performing the same calculation for $v$ gives
\begin{equation}\label{eq:hess}
 \begin{aligned}
 A_2 H_U-PH_V&=V^p(a-pb)^2+2U\big((a')^2-a^2/r^2\big),\\
 A_2 H_V-QH_U&=U^q(b-qa)^2+2V\big((b')^2-b^2/r^2\big).
 \end{aligned}
\end{equation}
The first right hand side is nonnegative wherever $H_U<0$, since
$a'>a/r>0$ there. With $h_-=\max\{-h,0\}$, the negative-part
inequality yields
\[
 A_2(H_U)_-\le-\chi_{\{H_U<0\}}A_2H_U\le P(H_V)_- .
\]
Here $\chi_D$ denotes the indicator of $D$. The other equation gives
$A_2(H_V)_-\le Q(H_U)_-$. Smooth radial expansions give $H_U,H_V=O(r^2)$
at zero. At infinity they decay exponentially by boundedness of $a,b$,
the equations and \eqref{eq:exp}. Lemma~\ref{lem:angular} now implies
$H_U,H_V\ge0$, as required.
\end{proof}

To estimate the radial energy, set
\begin{equation}\label{eq:energy}
 E(r)=U'V'-UV+\frac{V^{p+1}}{p+1}+\frac{U^{q+1}}{q+1}.
\end{equation}
By the equations and \eqref{eq:exp}, $E'=-2BU'V'$ and $E(\infty)=0$.
In particular $E\ge0$. We claim that
\begin{equation}\label{eq:energybound}
               \frac{E}{UV}\le\frac{2Bab}{a+b}.
\end{equation}
In dimension one $E=0$ and this holds with equality.
For $N\ge2$, Lemma~\ref{lem:log} implies that
\[
             \frac{ab}{r(a+b)}=\left(\frac r a+\frac r b\right)^{-1}
\]
is nonincreasing. As $-(UV)'=(a+b)UV$, we obtain
\[
 E(r)=2(N-1)\int_r^\infty
 \frac{a(s)b(s)}{s(a(s)+b(s))}\bigl(-(UV)'(s)\bigr)\dd s
 \le \frac{2B(r)a(r)b(r)}{a(r)+b(r)}U(r)V(r).
\]
In particular, by \eqref{eq:energy},
\begin{equation}\label{eq:J}
 J=1-ab+\frac{2Bab}{a+b}\ \ge\ \frac f{p+1}+\frac g{q+1}>0 .
\end{equation}

\subsection{Pointwise comparison and integral inequalities on balls}

\begin{proof}[Proof of the comparison in Theorem~\ref{thm:slope}]
Suppose $0<p<1$. Let
\[
 \delta=pq-1,\qquad W=r^{N-1}UV,\qquad
 d=a-pb,\qquad S_0=f-pg-(1-p)(1+ab).
\]
It follows from \eqref{eq:ric} that
\begin{equation}\label{eq:d}
 d'=(a+b-B)d+S_0,\qquad (Wd)'=WS_0 .
\end{equation}
We show that $S_0'>0$ wherever $d\ge0$. First, using
\eqref{eq:ric} and \eqref{eq:energybound}, we compute
\begin{align}
 a'+pb'-\frac{\delta}{q+1}g
 &=(p+1)\frac{E}{UV}-(p+1)ab+a^2+pb^2-B(a+pb)\notag\\
 &\le (b-a)\left(\frac{B}{a+b}-1\right)d .\label{eq:sum}
\end{align}
The last factorization follows from
$2(p+1)ab-(a+pb)(a+b)=(b-a)(a-pb)$.
Since $(ab)'=b(a'+pb')+b'd$, we obtain on $\{d\ge0\}$
\begin{align*}
 (ab)'&\le\frac{\delta}{q+1}bg+
 \left[b(b-a)\left(\frac{B}{a+b}-1\right)+b^2-Bb+g-1\right]d\\
 &=\frac{\delta}{q+1}bg+(g-J)d .
\end{align*}
Here the coefficient $J$ is precisely the quantity in \eqref{eq:J}.
Using $b-qa=-qd-\delta b$ and $1-p>0$ gives
\begin{align}
 S_0'&=fd-pg(b-qa)-(1-p)(ab)'\notag\\
 &\ge \big[f+(pq+p-1)g+(1-p)J\big]d
          +\delta\left(p-\frac{1-p}{q+1}\right)bg>0. \label{eq:S}
\end{align}
Indeed $p(q+1)-(1-p)=pq-1+2p>0$.

The function $Wd$ tends to zero at both ends of $(0,\infty)$ by
\eqref{eq:origin}, \eqref{eq:btail} and exponential decay.
If it is positive anywhere, it has a positive interior maximum.
At that point $S_0=0$ by \eqref{eq:d}, whereas $(Wd)''=WS_0'>0$
by \eqref{eq:S}. This contradiction proves $d\le0$.
Any zero at a positive radius would again be a local maximum of
$Wd$ and lead to the same contradiction. Thus $a<pb$.
Since $(\log(U/V^p))'=pb-a>0$, the ratio $U/V^p$ is strictly increasing.
\end{proof}

We now compare the integrals of $U^{q+1}$, $V^{p+1}$ and $UV$ over
concentric balls. For all $p\le q$ satisfying \eqref{eq:range} we have
\begin{equation}\label{eq:allratios}
          a\le b,\qquad a<pb\qquad(r>0).
\end{equation}
For $p<1$ these follow from Theorem~\ref{thm:slope}. If $1\le p\le q$,
put $W=r^{N-1}UV$ as above. Then
\[
 [W(a-b)]'=W(f-g),\qquad
       (\log(g/f))'=(p+1)b-(q+1)a .
\]
At a positive maximum of $W(a-b)$ we would have $g/f=1$ and
$(g/f)'<0$. Thus $[W(a-b)]'$ would be positive immediately to its
right. Since $W(a-b)$ vanishes at both ends, $a\le b$.
For $p>1$ this gives $a<pb$. For $p=1$ we have $q>1$, and at any
interior contact $a=b$ the same maximum argument applies because
$(p+1)b-(q+1)a<0$ there.

Define the finite measures on $(0,\infty)$
\begin{equation}\label{eq:meas}
 \mathrm d\mu=U^{q+1}\dm,\qquad
 \mathrm d\nu=V^{p+1}\dm,\qquad
 \mathrm d\rho=UV\dm .
\end{equation}
The sphere area is omitted throughout. Cross-testing the equations gives
$\int\dd\mu=\int\dd\nu$. Put $c_0=\int\dd\nu/\int\dd\rho$.

\begin{lemma}\label{lem:mass}
For every $t>0$,
\begin{equation}\label{eq:ordering}
        \mu((0,t))\ge\nu((0,t))>c_0\rho((0,t)).
\end{equation}
If $h$ is nonincreasing, is not almost everywhere constant and belongs
to $L^1(\mu)\cap L^1(\rho)$, then
$\int h\dd\mu>c_0\int h\dd\rho$. The assertion with $\nu$ in place of
$\mu$ holds under the corresponding integrability assumption.
\end{lemma}
\begin{proof}
By \eqref{eq:allratios} and the radial equations,
\[
 \int_0^t(U^{q+1}-V^{p+1})\dm
      =\big[r^{N-1}(U'V-UV')\big]_{r=t}=W(t)(b(t)-a(t))\ge0 .
\]
Also $\mathrm d\nu/\mathrm d\rho=f$ is strictly decreasing since
$f'=f(a-pb)<0$. Its mean over $(0,t)$ with respect to $\rho$ strictly
exceeds its mean over the whole half-line. This proves \eqref{eq:ordering}.
For bounded $h$, integration by parts gives
\[
 \int h\dd\mu-c_0\int h\dd\rho
 =\int_0^\infty[\mu((0,t))-c_0\rho((0,t))]\,\mathrm d(-h)(t)>0 .
\]
The boundary terms vanish because the two measures being compared have
equal total mass. For unbounded $h$, truncate above and below and pass
to the limit. A fixed compact interval on which $h$ decreases by a
positive amount gives a positive lower bound for all sufficiently large
truncations. The proof for $\nu$ is identical.
\end{proof}

\section{Nondegeneracy up to translations}

\subsection{The nonradial part of the kernel}\label{subsec:nonradial}

Suppose that $\cL(\phi,\psi)=0$ in any of the three distributional
classes of Theorem~\ref{thm:main}. By \eqref{eq:weight},
$e^{\sigma|\cdot|}Q\phi\in L^2$, using H\"older's inequality and
$q+1>2$ in the finite-power case. As $\psi$ is tempered,
$\psi=R(Q\phi)$. It follows from \eqref{eq:weighted} that
\begin{equation}\label{eq:upgrade}
 e^{\sigma|\cdot|}\psi\in L^2,\qquad P\psi\in L^2,\qquad
              (\phi,\psi)\in H^2\times H^2 .
\end{equation}
The last assertion uses $\phi=R(P\psi)$. Interior estimates give
smoothness of both functions. Conversely the translation derivatives
solve the homogeneous equations and belong to all three classes by
\eqref{eq:exp}, hence also to $H^2\times H^2$.

Project the equations for $(\phi,\psi)$ onto a spherical harmonic of
degree $\ell\ge1$, or take the odd parts in dimension one.
The coefficient functions $u,v$ are smooth for $r>0$,
belong to $L^2(\mathrm dm)$ and are $O(r)$ at zero by smoothness and
zero spherical mean. They satisfy $A_\ell u=Pv$, $A_\ell v=Qu$.
The distributional inequality $A_\ell|u|\le\operatorname{sgn}(u)A_\ell u$
on $(0,\infty)$ follows by convex approximation of the absolute value
on compact subintervals. Hence $|u|,|v|$ satisfy Lemma~\ref{lem:angular}.
Thus the degrees above one vanish. In degree
one the absolute values solve the equations, so either both vanish
identically or both are strictly positive on $(0,\infty)$. Fix $r_0>0$.
The same alternative applies to
\[
                   (u,v)-\frac{u(r_0)}{u_1(r_0)}(u_1,v_1).
\]
Its first component vanishes at $r_0$. Thus the coefficient pair is
a multiple of $(u_1,v_1)$. The first harmonics are spanned by $x_j/r$,
so the entire nonradial part belongs to $\mathcal Z$.
The same conclusion holds for the odd part on the line.

\subsection{Two radial integral operators}

To exclude a nonzero radial kernel pair, we adapt the integral
argument of D.~Cassani and G.~Romani \cite{CR}. For bounded radial
functions let
\begin{equation}\label{eq:operators}
          \cP k=\frac{R(V^p k)}{U},\qquad
          \cQ h=\frac{R(U^q h)}{V}.
\end{equation}
We work in the real spaces $L^2(\mu)$ and $L^2(\nu)$ on $(0,\infty)$
with the measures in \eqref{eq:meas}. For $p<1$, the growth of $P$
at infinity requires an estimate on both coefficients of the
linearized system. The two bounds in \eqref{eq:weight} allow us to
prove compactness.

\begin{lemma}\label{lem:operators}
The maps $\cP:L^2(\nu)\to L^2(\mu)$ and
$\cQ:L^2(\mu)\to L^2(\nu)$ extend to compact injective contractions.
They are adjoints of each other, preserve constants and take functions
with nonincreasing representatives to functions with nonincreasing
representatives.
\end{lemma}

\begin{proof}
Each row of either kernel is a probability measure since $\cP1=\cQ1=1$.
For nonnegative functions, symmetry of $K$ and Tonelli's theorem give
\[
 \int\cP k\dd\mu=\int k\dd\nu,\qquad
 \int\cQ h\dd\nu=\int h\dd\mu .
\]
These identities and Jensen's inequality give the contractions.
The integral formulas hold for all elements of the indicated spaces
by nonnegative truncation and decomposition into positive and negative
parts. As $\int |h|\cP|k|\dd\mu<\infty$, Fubini's theorem gives
$\ip{h}{\cP k}_{L^2(\mu)}=\ip{\cQ h}{k}_{L^2(\nu)}$.
If $\cP k=0$, take bounded truncations $k_j\to k$ in $L^2(\nu)$.
Then $R(V^p k_j)=U\cP k_j\to0$ in $L^2_{\loc}$, whereas
$V^p k_j\to V^p k$ in $L^2_{\loc}$. Applying $A$ in distributions
proves $k=0$. Interchanging the two weights proves injectivity of $\cQ$.

On the full space $L^2(\R^N)$ consider the operator initially defined
on compactly supported functions by
\begin{equation}\label{eq:compactB}
                  \cB h=\sqrt Q\,R(\sqrt P\,h).
\end{equation}
For $m(x)=e^{\sigma |x|/2}$ with \eqref{eq:sigma}, we have
\[
             \cB=(\sqrt Q\,m)\,(m^{-1}Rm)\,(m^{-1}\sqrt P).
\]
The middle factor is bounded on $L^2$ because its kernel is dominated
by $\mathcal K_{\sigma/2}(x-y)$. Both outside multipliers are bounded and vanish
at infinity by \eqref{eq:weight}. Cutting them off on balls gives
compact operators by the local compact embedding of $H^2$ into $L^2$,
and the error tends to zero in operator norm. Thus $\cB$ extends
compactly to all of $L^2$. The isometries
\[
 k\mapsto V^{(p+1)/2}k,\qquad h\mapsto U^{(q+1)/2}h
\]
from $L^2(\nu)$ and $L^2(\mu)$ onto $L^2(\mathrm dm)$ identify
$\sqrt{pq}\,\cP$ with the radial part of $\cB$. This proves compactness
of $\cP$ and its adjoint.

For the order property we give the explicit kernel. With respect to
$\mathrm dm$ the radial resolvent has kernel
\begin{equation}\label{eq:green}
       G(r,s)=y(\min\{r,s\})z(\max\{r,s\}).
\end{equation}
For $N\ge2$, set $\gamma=(N-2)/2$ and
$y(r)=r^{-\gamma}I_\gamma(r)$, $z(r)=r^{-\gamma}K_\gamma(r)$,
where $I_\gamma,K_\gamma$ are the modified Bessel functions.
For $N=1$ take $y(r)=\cosh r$, $z(r)=e^{-r}$.
They solve $A_0 h=0$ on the half-line, with $y$ regular at zero,
$y'(0)=0$, and $z$ decaying at infinity.
The identity $r^{N-1}(y'z-yz')=1$ gives the jump condition in
\eqref{eq:green}. This proves the formula by integration for compactly
supported radial data and then by approximation.
For later use we record, with $m_0=(N-1)/2$,
\begin{equation}\label{eq:besselasym}
 \lim_{r\to\infty}r^{m_0}e^{-r}y(r)=c_1>0,\qquad
 \lim_{r\to\infty}r^{m_0}e^{r}z(r)=c_2>0 .
\end{equation}
For the Wronskian and the large-argument asymptotics of the modified
Bessel functions, see \cite[(10.28.2), (10.40.1) and (10.40.2)]{DLMF}.

For $r_1<r_2$, the quotient $G(r_2,s)/G(r_1,s)$ is constant outside
$[r_1,r_2]$ on each side and increasing inside, since $(y/z)'>0$.
For bounded nonincreasing $k$ we have
\begin{align*}
 &U(r_1)U(r_2)\big[\cP k(r_1)-\cP k(r_2)\big]\\
 &\quad=\int_{s<t}[k(s)-k(t)]V(s)^pV(t)^p
 \begin{vmatrix}
 G(r_1,s)&G(r_1,t)\\
 G(r_2,s)&G(r_2,t)
 \end{vmatrix}
 \dm(s)\dm(t)\ge0 .
\end{align*}
The determinant is nonnegative by the quotient property. Replacing
$V^p$ by $U^q$ and the normalizing factor by $V(r_1)V(r_2)$ gives
the assertion for $\cQ$. Truncation and an almost everywhere convergent
subsequence extend the assertion to both $L^2$ spaces.
\end{proof}

\subsection{The radial spectral gap}

Set $T=\cP\cQ$ on $L^2(\mu)$. This operator is compact, self-adjoint,
nonnegative and injective. Since $T1=1$ and $T$ is a contraction, its
largest eigenvalue is one. Equality in $\|\cQ h\|_{L^2(\nu)}
\le\|h\|_{L^2(\mu)}$ requires equality in Jensen's inequality in
almost every row. Those rows have strictly positive densities, so $h$
is constant. This proves simplicity. Denote by $\theta$ the largest
eigenvalue on the orthogonal complement of the constants. Then
$0<\theta<1$.

There is a nonincreasing real eigenfunction $h$ for $\theta$.
Indeed, for $t>0$ put
\[
       h_t=\chi_{(0,t)}-\frac{\mu((0,t))}{\mu((0,\infty))}.
\]
For some $t$ its projection onto the $\theta$ eigenspace is nonzero.
Otherwise each eigenfunction in that space would integrate to zero on
every interval $(0,t)$ and vanish almost everywhere.
By the spectral theorem $\theta^{-j}T^j h_t$ converges in $L^2(\mu)$
to this nonzero projection. All the iterates have nonincreasing
representatives by Lemma~\ref{lem:operators}, and hence so does their
limit $h$. Setting $k=\cQ h$ gives
\begin{equation}\label{eq:eigen}
 \cQ h=k,\qquad \cP k=\theta h,\qquad
            \int h\dd\mu=\int k\dd\nu=0 .
\end{equation}
Both $h$ and $k$ are nonincreasing and nonconstant.

\begin{proposition}\label{prop:gap}
Let $\sigma_{0,1},\sigma_{0,2}$ be the two largest singular values of the
radial restriction of $\cB$, counted with multiplicity. Then
\begin{equation}\label{eq:gap}
            \sigma_{0,1}=\sqrt{pq},\qquad
            \sigma_{0,2}^2=pq\theta<1.
\end{equation}
The first right singular space is spanned by $V^{(p+1)/2}$.
\end{proposition}
\begin{proof}
The singular value identities and the first singular space follow from
the two isometries in the proof of Lemma~\ref{lem:operators}.
It remains to prove $pq\theta<1$.
Introduce the functions
\[
 \xi=\frac{N}{q+1}+\frac{rU'}{U},\qquad
 \eta=\frac{N}{p+1}+\frac{rV'}{V},\qquad
 D=2-N+\frac{N}{p+1}+\frac{N}{q+1}.
\]
By \eqref{eq:btail} and \eqref{eq:exp}, $\xi\in L^2(\mu)$,
$\eta\in L^2(\nu)$. Using
$A(x\cdot\nabla U)=x\cdot\nabla(AU)+2AU-2U$ and the equation for $V$,
we find
\begin{align*}
 A(U\xi)&=pV^p\eta+D V^p-2U,\\
 A(V\eta)&=qU^q\xi+D U^q-2V .
\end{align*}
The two right hand sides are in $L^2$. Inverting $A$ and dividing by
the respective components gives
\begin{equation}\label{eq:dilation}
 \xi-p\cP\eta=D-2\frac{RU}{U},\qquad
 \eta-q\cQ\xi=D-2\frac{RV}{V}.
\end{equation}
In particular $RU/U\in L^2(\mu)$ and $RV/V\in L^2(\nu)$.
This supplies the missing integrability for the mixed measure.
By Tonelli's theorem and \eqref{eq:eigen},
\begin{align*}
 \int |k|\dd\rho
 &\le\int\cQ|h|\dd\rho=\int |h|\frac{RU}{U}\dd\mu<\infty,\\
 \theta\int |h|\dd\rho
 &\le\int\cP|k|\dd\rho=\int |k|\frac{RV}{V}\dd\nu<\infty.
\end{align*}
Lemma~\ref{lem:mass} and the zero means in \eqref{eq:eigen} now give
\begin{equation}\label{eq:negative}
                       \int h\dd\rho<0,\qquad \int k\dd\rho<0 .
\end{equation}

Let $X=\int \xi h\dd\mu$ and $Y=\int\eta k\dd\nu$. Direct integration
gives
\[
 \int_0^t\xi\dd\mu=\frac{t^N U(t)^{q+1}}{q+1}>0,\qquad
 \int_0^t\eta\dd\nu=\frac{t^N V(t)^{p+1}}{p+1}>0 .
\]
Both expressions tend to zero at infinity. Integrating against
$\mathrm d(-h)$ and $\mathrm d(-k)$ with the truncation argument of
Lemma~\ref{lem:mass} shows that $X,Y>0$.
Test the equations in \eqref{eq:dilation} by $h$ in $L^2(\mu)$ and
$k$ in $L^2(\nu)$, respectively. Adjointness and \eqref{eq:eigen} yield
\begin{align*}
 X-pY&=-2\int h\frac{RU}{U}\dd\mu=-2\int k\dd\rho>0,\\
 Y-q\theta X&=-2\int k\frac{RV}{V}\dd\nu=-2\theta\int h\dd\rho>0 .
\end{align*}
Here the last equalities use the same kernel pairings as above, now
justified by absolute integrability. Hence $X>pY>pq\theta X$, which
proves the strict bound.
\end{proof}

\begin{proof}[Proof of Theorem~\ref{thm:main}\textup{(i)}]
Regularity and symmetry follow from Lemmas~\ref{lem:decay}
and~\ref{lem:center}. We proved in Section~\ref{subsec:nonradial}
that the nonradial part of any kernel pair belongs to $\mathcal Z$.
Let $(\phi,\psi)$ denote the spherical average of the given kernel
pair, or its even part on the line. Since the coefficients are radial,
$\cL(\phi,\psi)=0$. Set $H=\phi/U$ and $L=\psi/V$.
By \eqref{eq:weight} and \eqref{eq:upgrade},
\[
 \int H^2\dd\mu=\int U^{q-1}\phi^2\dm<\infty,\qquad
 \int L^2\dd\nu=\int V^{p-1}\psi^2\dm<\infty .
\]
Inverting the two equations gives $H=p\cP L$ and $L=q\cQ H$.
Thus $TH=H/(pq)$. Since $pq>1$ and $T1=1$, $H$ has zero mean.
Proposition~\ref{prop:gap} forces $H=0$, whence $L=0$.
The reverse inclusion was proved after \eqref{eq:upgrade}.
\end{proof}

\section{Uniqueness by continuation}\label{sec:uniqueness}

We call a positive finite-energy solution centered if its common maximum
is at the origin. We follow the continuation argument in \cite{CR}.
To allow $p$ to pass through one, we write the system as a single equation
for $V$ and use a norm that controls perturbations relative to $V$ at
infinity.

Fix an admissible pair with $p\le q$ and put
$\zeta=1/(p+1)+1/(q+1)$. In the coordinates $(1/(p+1),1/(q+1))$ join
$(\zeta/2,\zeta/2)$ to the given point by a line segment. Denote the corresponding
path of exponents by $\Gamma$. It is compact, lies in \eqref{eq:range}
and satisfies $p\le q$ throughout.

\subsection{Compactness of centered solutions}

\begin{lemma}\label{lem:centeredbounds}
The centered solutions with exponents on $\Gamma$ are uniformly bounded
and tend to zero uniformly as $r\to\infty$.
\end{lemma}
\begin{proof}
Suppose that along a sequence $(p_j,q_j)\to(p,q)$ on $\Gamma$ the
central values are unbounded. Write
\[
 \alpha=\frac{2(p+1)}{pq-1},\qquad \beta=\frac{2(q+1)}{pq-1}
\]
and define $\alpha_j,\beta_j$ in the same way. Passing to a subsequence,
we may assume
\[
 M_j=\max\{U_j(0)^{1/\alpha_j},V_j(0)^{1/\beta_j}\}\longrightarrow\infty.
\]
The functions
\[
 u_j(x)=M_j^{-\alpha_j}U_j(x/M_j),\qquad
 v_j(x)=M_j^{-\beta_j}V_j(x/M_j)
\]
take values in $(0,1]$, with $\max\{u_j(0),v_j(0)\}=1$. Since
$\alpha_j+2=p_j\beta_j$ and $\beta_j+2=q_j\alpha_j$, they solve
\[
 -\Delta u_j+M_j^{-2}u_j=v_j^{p_j},\qquad
 -\Delta v_j+M_j^{-2}v_j=u_j^{q_j}.
\]
Interior $W^{2,t}$ estimates with $t>N$ give a subsequence converging in
$C^1_{\loc}$ to a nonzero radial pair $(u,v)$ satisfying
\[
                  -\Delta u=v^p,\qquad -\Delta v=u^q .
\]
Both components are positive by the strong maximum principle, and hence
smooth. For $N\ge3$ the nonexistence of such radial solutions was
proved by E.~Mitidieri \cite{Mitidieri} and by J.~Serrin and H.~Zou \cite{SZ}.
We give the argument here for all dimensions. Integration gives
\[
 -r^{N-1}u'(r)=\int_0^r v(s)^p\dm(s)>0,
 \qquad -r^{N-1}v'(r)=\int_0^r u(s)^q\dm(s)>0 .
\]
For $N\le2$, integrating $-u'(r)\ge -u'(1)r^{1-N}$ from $1$ to infinity
contradicts positivity. For $N\ge3$, monotonicity of $v$ and of
$-r^{N-1}u'$ gives
\[
 \frac{r^2}{N}v(r)^p\le -ru'(r)\le (N-2)u(r).
\]
Indeed $u(r)\ge\int_r^\infty(-u'(s))\dd s\ge -ru'(r)/(N-2)$.
Combining these inequalities with the corresponding ones for $v$ yields
\[
 u+r|u'|\le Cr^{-\alpha},\qquad v+r|v'|\le Cr^{-\beta}.
\]
Now put
\[
 \Pi(r)=r^N\left(u'v'+\frac{u^{q+1}}{q+1}+\frac{v^{p+1}}{p+1}\right)
   +Nr^{N-1}\left(\frac{uv'}{q+1}+\frac{vu'}{p+1}\right).
\]
The radial equations give $\Pi'=(2-N+N\zeta)r^{N-1}u'v'>0$.
But $\Pi(0)=0$ and $|\Pi(r)|\le Cr^{N-2-\alpha-\beta}\to0$ at
infinity since $\alpha+\beta=2\zeta/(1-\zeta)>N-2$. This proves the uniform bound.

For any sequence of centered solutions we may now pass to a subsequence
on which the exponents converge and the solutions converge in
$C^1_{\loc}$. At the maximum,
\[
 U_j(0)\le V_j(0)^{p_j},\qquad V_j(0)\le U_j(0)^{q_j}.
\]
Since $p_jq_j>1$, both central values are at least one.
The limit $(U,V)$ solves \eqref{eq:LE} for the
limiting exponents and is positive and radially nonincreasing.
Its limits $(u_\infty,v_\infty)$ at infinity solve
$u_\infty=v_\infty^p$, $v_\infty=u_\infty^q$. Indeed, translates of
$(U,V)$ by vectors tending to infinity converge locally uniformly to
these constants, and interior estimates give convergence in $C^1_{\loc}$.
Thus $U',V'\to0$. The inequality $E(r)\ge0$ from \eqref{eq:energy}
passes to the limit at every fixed radius. It excludes $(1,1)$ since
then $E(\infty)=\zeta-1<0$. Hence $(u_\infty,v_\infty)=(0,0)$.
If the decay were not uniform, some subsequence would satisfy
$U_j(r_j)+V_j(r_j)\ge c>0$ at radii $r_j\to\infty$. Monotonicity
would give $U(r)+V(r)\ge c$ at each fixed $r$, a contradiction.
\end{proof}

\subsection{Precise decay at infinity}

Set $m_0=(N-1)/2$ and $\varrho(r)=(1+r)^{-m_0}e^{-r}$. For continuous
radial functions define the Banach spaces $X$ and $B_t$ by finiteness
of the respective norms
\[
 \|v\|_X=\sup_{r\ge0}\frac{|v(r)|}{\varrho(r)},\qquad
 \|f\|_{B_t}=\sup_{r\ge0}e^{tr}|f(r)|.
\]
Write $X_+=\{v\in X:\inf_{r\ge0}v(r)/\varrho(r)>0\}$, an open subset of
$X$. By \eqref{eq:weighted}, $R$ is bounded on $B_t$ for $0<t<1$.
For $\lambda>1$ we claim that $R:B_\lambda\to X$ is compact and sends
each nonnegative nonzero function into $X_+$.
In fact, for $r>0$ formula \eqref{eq:green} gives
\[
 Rf(r)=z(r)\int_0^r y(s)f(s)\dm(s)
       +y(r)\int_r^\infty z(s)f(s)\dm(s).
\]
For $\|f\|_{B_\lambda}\le1$ and $r\ge1$, \eqref{eq:besselasym} yields
\[
 \left|\frac{Rf(r)}{\varrho(r)}
 -\frac{z(r)}{\varrho(r)}\int_0^\infty y(s)f(s)\dm(s)\right|
 \le C_\lambda(1+r)^{m_0}e^{-(\lambda-1)r}.
\]
The integral is uniformly bounded and $z/\varrho$ tends to a positive
constant. Local compactness follows from interior elliptic estimates.
Taking a subsequence on which the integrals converge and $Rf$ converges
locally uniformly therefore gives convergence in $X$. For $f\ge0$,
$f\not\equiv0$, the limit of $Rf/\varrho$ at infinity is positive, and
$Rf>0$ on compact sets. This proves the claim.

\begin{proof}[Proof of the limits in Theorem~\ref{thm:slope}]
For $p<1$ choose $\kappa<1$ with $pq\kappa>1$.
By \eqref{eq:exp}, $U^q\in B_\lambda$ for $\lambda=pq\kappa$.
The preceding representation gives
\[
 \lim_{r\to\infty}\frac{V(r)}{\varrho(r)}
       =c_2\int_0^\infty y(s)U(s)^q\dm(s)=c_V>0 .
\]
Let $e$ be a unit vector. For each fixed $x$ the ratio
$V(|re-x|)/V(r)$ tends to $\exp(e\cdot x)$.
Choose $\epsilon>0$ such that $p(1+\epsilon)<1$. By \eqref{eq:btail},
integrating the logarithmic derivative between $r$ and $|re-x|$ gives
\[
 \frac{V(|re-x|)}{V(r)}\le C_\epsilon e^{(1+\epsilon)|x|}.
\]
Indeed, the part of that interval in a fixed ball contributes a bounded
amount to the logarithm. The convolution formula for $U$ and
$\mathcal K_{p(1+\epsilon)}\in L^1$ now give by dominated convergence
\[
 \lim_{r\to\infty}\frac{U(r)}{V(r)^p}
   =\int_{\R^N} K(x)e^{p e\cdot x}\dd x
   =\int_0^\infty e^{-(1-p^2)t}\dd t=\frac1{1-p^2}.
\]
The second equality follows by completing the square in \eqref{eq:kernelK}.
\end{proof}

\subsection{Continuation through the linear exponent}

Fix $(p_0,q_0)\in\Gamma$. Since $q_0\min\{p_0,1\}>1$, we can choose
$\gamma,\lambda$ and a neighborhood of $(p_0,q_0)$ such that
\begin{equation}\label{eq:contweights}
      0<\gamma<\min\{p,1\},\qquad 1<\lambda<q\gamma
\end{equation}
there, with both gaps bounded away from zero. For centered solutions
on this part of $\Gamma$, Lemmas~\ref{lem:centeredbounds} and
\ref{lem:decay} give $\|U\|_{B_\gamma}\le C$, by taking $\kappa<1$
sufficiently close to one. Thus $U^q$ is bounded in $B_\lambda$ and
$V=R(U^q)\in X_+$. If the exponents converge to $(p_0,q_0)$, a
subsequence of the second components converges in $X$. Its limit is the
second component of the positive local limit in the preceding proof.
The uniform exponential bounds give \eqref{eq:finite} for that limit
by applying $R$ to each equation. In particular the limit belongs to
$X_+$.

For exponents in this neighborhood and $v\in X_+$ define
\[
              T(p,q,v)=R\bigl(F_q(R(v^p))\bigr).
\]
A fixed point gives a positive radial solution with $U=R(v^p)$ and
$V=v$. The bounds $U\in B_\gamma$, $v\in X$ imply \eqref{eq:finite},
so the solution is centered. Conversely, each centered solution on the
path gives such a fixed point.

The map $T$ is $C^1$ in all three variables. For the inner power
write $v=\varrho h$. Locally $0<c\le h\le C$, and in the norm of
$B_\gamma$ the power is represented by $e^{\gamma r}\varrho^p h^p$.
Its first derivatives in $p,h$ are continuous in the supremum norm,
since $e^{\gamma r}\varrho^p(1+|\log\varrho|)$ tends uniformly to zero at
infinity by \eqref{eq:contweights}. This gives a $C^1$ map into
$B_\gamma$. For the outer power write $u=e^{-\gamma r}k$ with $k$
bounded. In the norm of $B_\lambda$ its expression is
$e^{-(q\gamma-\lambda)r}F_q(k)$. The function $(q,s)\mapsto F_q(s)$
is $C^1$ for $q>1$, including at $s=0$, and the exponential factor
absorbs the additional $r$ in the $q$ derivative. In each case uniform
continuity of the scalar derivatives on bounded closed parameter and
value intervals, together with the uniform tail bounds, gives Fr\'echet
differentiability by the mean value formula. The mapping properties of
$R$ prove the assertion.

At a centered solution,
\[
                  D_vT(p,q,V)h=R\bigl(QR(Ph)\bigr).
\]
This operator is compact on $X$ by the compactness of the outer
resolvent. If $h=D_vT(p,q,V)h$, then $(R(Ph),h)\in B_\gamma\times X$
is a radial kernel pair in $L^2\times L^2$. Theorem~\ref{thm:main}(i)
gives $h=0$. Thus $I-D_vT$ is invertible by the Fredholm alternative.
The implicit function theorem gives exactly one nearby fixed point
for each nearby exponent pair, including when $p_0=1$.

\begin{proof}[Proof of Theorem~\ref{thm:main}(ii)]
At each point of $\Gamma$ the set of centered second components is
compact in $X$ and each of its elements is isolated. It is therefore
finite. Choose disjoint neighborhoods of these elements on which the
implicit function theorem applies. If additional centered solutions
existed outside these neighborhoods for parameters approaching the
given point, a subsequence of their second components would converge
in $X$ to an element of the original set, a contradiction. Thus the
number of centered solutions is locally constant and hence constant
on $\Gamma$.

At the diagonal endpoint put $s=2/\zeta-1>1$. Testing the difference of
the equations gives
\[
 \|U-V\|_{H^1}^2=\int(V^s-U^s)(U-V)\le0.
\]
Consequently $U=V=u$ and $Au=u^s$. For $N\ge2$, M.~K.~Kwong
\cite{Kwong} proved that there is at most one positive radial solution
decaying at infinity. We use the formulation in
\cite[Theorem~5.1]{Frank} with dimension $N$ and power parameter $s+1$.
For $N=1$ the first integral
$(u')^2=u^2-2u^{s+1}/(s+1)$ fixes
$u(0)=((s+1)/2)^{1/(s-1)}$ since $u'(0)=0$. Uniqueness for the
initial value problem then gives the same conclusion.
Proposition~\ref{prop:ground} provides a positive ground state for each
pair of exponents. Hence the number of centered solutions is one at
the diagonal and throughout $\Gamma$. Every positive finite-energy
solution is therefore a common translate of a positive ground state.
\end{proof}

\section{Consequences of nondegeneracy}

\subsection{The projected inverse and radial isolation}

Fix $p\le q$ and center $(U,V)$ at the origin. If $p<1$, translating
a nonzero test function $\psi$ to infinity leaves its $H^2$ norm
unchanged while $\|P\psi\|_2$ tends to infinity. In the spaces
\eqref{eq:spaces} we can absorb this term into a triangular isomorphism.

\begin{proof}[Proof of Theorem~\ref{thm:inverse}]
Since $w$ is bounded below by a positive constant,
$L^2_w\hookrightarrow L^2$. Thus $(\phi,\psi)\mapsto(A\phi,A\psi)$
is an isometric isomorphism from $\cX_w$ onto $\cY_w$.
We claim that
\begin{equation}\label{eq:profileweight}
                 \|wRG\|_2\le C\|wG\|_2,\qquad G\in L^2_w .
\end{equation}
For $p\ge1$ this follows from $\|K\|_1=1$. For $p<1$ choose
$\epsilon>0$ so that $t=(1-p)(1+\epsilon)<1$.
By \eqref{eq:btail}, $|(\log w)'|\le t$ outside a fixed ball.
Integrating between $|x|$ and $|y|$ and using boundedness of $\log w$
on the ball gives
\[
 \frac{w(x)}{w(y)}\le C e^{t|x-y|},\qquad
 w|RG|\le C\mathcal K_t*(w|G|).
\]
Young's inequality proves \eqref{eq:profileweight}.

As $P/w$ is bounded, the map
\[
 D(\phi,\psi)=(A\phi-P\psi,A\psi)
\]
is bounded from $\cX_w$ to $\cY_w$ and has bounded inverse
$D^{-1}(F,G)=(R(F+P RG),RG)$ by \eqref{eq:profileweight}.
The multiplier $wQ$ is bounded and tends to zero at infinity
by \eqref{eq:weight}. Hence $\phi\mapsto Q\phi$ is compact from $H^2$
to $L^2_w$. Indeed, restriction to a ball is compact into $L^2$,
and the norm of the omitted part is bounded by the supremum of $wQ$
outside that ball. Thus $\cL(\phi,\psi)=D(\phi,\psi)-(0,Q\phi)$
is Fredholm of index zero.

The translation pairs belong to $\cX_w$ since
$wA\partial_j V=wQ\partial_j U\in L^2$. By Theorem~\ref{thm:main}
they span the kernel. For $(F,G)=\cL(\phi,\psi)$, self-adjointness
of $A$ on $H^2$ gives
\[
 \int(F\partial_j V+G\partial_j U)
 =\int\phi(A\partial_j V-Q\partial_j U)
      +\int\psi(A\partial_j U-P\partial_j V)=0 .
\]
The $N$ functionals in \eqref{eq:compat} are continuous on $\cY_w$
and linearly independent since the derivatives $\partial_j V$
are independent. Their common null space has codimension $N$,
which equals the codimension of $\Ran\cL$. This proves the range
formula. The restriction of $\cL$ to $X_0$ is a bounded bijection
onto this closed range. The bounded inverse theorem gives the estimate.
\end{proof}

When $p\ge1$, we may also regard $\cL$ as an operator on $L^2\times L^2$
with domain $H^2\times H^2$. Both multipliers are bounded, so the
Hilbert space adjoint has the same domain. With $\mathcal S(f,g)=(g,f)$,
transposing the multiplication matrix gives
\[
 \cL^*=\mathcal S\cL\mathcal S,\qquad
 \ker\cL^*=\mathcal S\mathcal Z,\qquad
 \Ran\cL=(\ker\cL^*)^\perp .
\]

\begin{corollary}\label{cor:isolation}
For fixed exponents satisfying \eqref{eq:range}, the centered positive
solution is isolated in $C_0(\R^N)^2$ among solutions of
$Au=F_p(v)$, $Av=F_q(u)$ that are radial about the origin,
with no sign restriction. The same holds in
$W^{2,m}(\R^N)^2$ for $\max\{1,N/2\}<m<\infty$.
\end{corollary}

\begin{proof}
Suppose that radial solutions $(u_n,v_n)\ne(U,V)$ converge uniformly
to $(U,V)$ in $C_0(\R^N)^2$. By Lemma~\ref{lem:decay} the estimates
\eqref{eq:exp} hold uniformly in $n$. Put
\[
 d_n=\|u_n-U\|_\infty,\qquad
 h_n=(u_n-U)/d_n,\qquad k_n=(v_n-V)/d_n .
\]
Here $d_n>0$ by injectivity of $F_p$. With the quotients extended by
the derivatives at equal arguments, set
\[
 P_n=\frac{F_p(v_n)-F_p(V)}{v_n-V},\qquad
 Q_n=\frac{F_q(u_n)-F_q(U)}{u_n-U}.
\]
Since $U,V$ have positive minima on compact sets, the quotients
converge locally uniformly to $P,Q$, respectively.
If $p<1$, the function $(F_p(s)-1)/(s-1)$ extends to a bounded
function on $\R$. Taking $s=v_n/V$ gives $|P_n|\le C V^{p-1}$
even where $v_n$ is negative. For $p\ge1$ the $P_n$ are uniformly
bounded. Fix $\sigma$ as in \eqref{eq:sigma} and take $\kappa<1$
so close to one that $\eta=\tau\kappa(q-1)>\sigma$.
The mean value theorem and \eqref{eq:exp} give
\[
 |Q_n|\le q\max\{|u_n|,U\}^{q-1}\le C e^{-\eta|x|}.
\]
Since $k_n=R(Q_n h_n)$ and $\|h_n\|_\infty=1$,
\eqref{eq:weighted} yields $|k_n|\le C e^{-\sigma|x|}$.
By \eqref{eq:weight} and the bounds on $P_n$ there is a $c\in(0,1)$
such that $|P_n k_n|\le C e^{-c|x|}$. Applying \eqref{eq:weighted}
to $h_n=R(P_n k_n)$ gives $|h_n|\le C e^{-c|x|}$.

The two convolutions are equicontinuous since their sources are
uniformly bounded and translations of $K$ are continuous in $L^1$.
Together with the uniform decay this gives a uniformly convergent
subsequence with radial limit $(h,k)$ and $\|h\|_\infty=1$.
Passing to the limit in the equations on compact sets gives
$\cL(h,k)=0$, contrary to Theorem~\ref{thm:main}.
Finally $(U,V)\in W^{2,m}(\R^N)^2$ by \eqref{eq:exp} and the resolvent
estimate. The Sobolev assertion follows from $W^{2,m}\hookrightarrow C_0$
in the stated range.
\end{proof}

\subsection{The Morse index of the reduced functional}\label{sec:second-variation}

Assume \eqref{eq:range} and $0<p\le1$. Fix a positive finite-energy
solution $(U,V)$ centered at the origin. Since $q+1>r_p\ge2$ and
$W^{2,r_p}$ embeds continuously into $L^{q+1}$, the reduced functional
$\cJ$ in \eqref{eq:action} is of class $C^2$ on $W^{2,r_p}$.
Indeed, for $s>2$ the map $z\mapsto |z|^{s-2}$ is continuous from
$L^s$ to $L^{s/(s-2)}$ by the power inequalities and H\"older's
inequality. Integrating the scalar second derivative along line
segments then gives the continuous second derivative
$(s-1)\int |z|^{s-2}hk$ of $\int |z|^s/s$ in directions $h,k\in L^s$.
For $s=2$ the second derivative is constant.
Since $(r_p-1)(AU)^{r_p-2}=P^{-1}$, we have
\begin{equation}\label{eq:reduced-hessian}
 \cJ''(U)[\phi,\zeta]=
 \int \frac{A\phi\,A\zeta}{P}-\int Q\phi\zeta .
\end{equation}

Denote by $\cD$ the completion of $W^{2,r_p}$ in the inner product
\[
 \ip{\phi}{\zeta}_{\cD}=\int\frac{A\phi\,A\zeta}{P}.
\]
For $p<1$, H\"older's inequality gives
$\|\phi\|_{\cD}^2\le p^{-1}\|V\|_{p+1}^{1-p}\|A\phi\|_{r_p}^2$.
For $p=1$ we have $\cD=H^2$ with norm $\|A\phi\|_2$.
In both cases $C_c^\infty$ is dense in $\cD$.
The isometry $I\phi=P^{-1/2}A\phi$ maps $\cD$ onto $L^2$,
since $I R(\sqrt P\,g)=g$ for $g\in C_c^\infty$.
By \eqref{eq:compactB}, the compact operator $\cB$ satisfies
\[
                    \sqrt Q\,\phi=\cB I\phi
\]
first for $\phi\in C_c^\infty$. Thus if $(\phi_n)\subset C_c^\infty$
is Cauchy in $\cD$, both $(\phi_n)$ and $(A\phi_n)$ are Cauchy in
$L^2$ on compact sets,
as $P,Q$ are smooth and positive there. Interior estimates give a
limit in $H^2_{\loc}$. This limit determines the element of $\cD$
uniquely since $I\phi=P^{-1/2}A\phi$ locally. In particular,
\eqref{eq:reduced-hessian} extends to $\cD$, where its representing
operator is unitarily equivalent to $\mathrm{Id}-\cB^*\cB$.

\begin{proposition}\label{prop:reduced-index}
The reduced Hessian has Morse index one on both $W^{2,r_p}$ and $\cD$.
Its kernel in either space is $\spanof\{\partial_jU:1\le j\le N\}$.
For some $c>0$ depending on the solution,
\begin{equation}\label{eq:reduced-coercivity}
 \cJ''(U)[\phi,\phi]\ge c\|\phi\|_{\cD}^2
\end{equation}
for all $\phi\in\cD$ satisfying
\begin{equation}\label{eq:reduced-tangent}
 \int U^q\phi=0,\qquad \int Q\partial_jU\,\phi=0
 \quad(1\le j\le N).
\end{equation}
\end{proposition}

\begin{proof}
The index is the maximal dimension of a subspace on which the form
is negative definite. The functions $\partial_jU$ lie in $W^{2,r_p}$
since $A\partial_jU=P\partial_jV$ and $|\nabla V|/V$ is bounded.
Testing the equations for $V$ and its derivatives gives
\[
 \ip{U}{\phi}_{\cD}=\frac1p\int U^q\phi,\qquad
 \ip{\partial_jU}{\phi}_{\cD}=\int Q\partial_jU\,\phi .
\]
The identities extend from test functions by continuity, since
$\sqrt Q\,\phi\in L^2$. Hence \eqref{eq:reduced-tangent} imposes
orthogonality in $\cD$ to $U$ and its translation derivatives.
In particular the first condition is the tangent condition for
the constraint $\int |u|^{q+1}=\int U^{q+1}$ on $W^{2,r_p}$.
We obtain
\[
 \cJ''(U)[U,\phi]=(1-pq)\ip{U}{\phi}_{\cD},\qquad
 \cJ''(U)[\partial_jU,\phi]=0 .
\]

Spherical averaging, or taking the even part if $N=1$, is an
orthogonal projection for the inner product of $\cD$ and splits
both terms of \eqref{eq:reduced-hessian}. On the radial subspace,
$IU=V^{(p+1)/2}/\sqrt p$ is a first right singular vector of $\cB$.
The second radial singular value $\sigma_{0,2}$ is less than one by
\eqref{eq:gap}. Thus $\|\cB I\phi\|_2\le \sigma_{0,2}\|\phi\|_{\cD}$
for radial $\phi\perp_{\cD} U$.

For the other subspace we use the positive functions $u_1=-U'$ and
$v_1=-V'$ in \eqref{eq:trans}. First take $\phi\in C_c^\infty$
with zero spherical mean, and put $F=\phi/u_1$ for $r>0$.
When $N=1$, $\phi$ is odd and $u_1,v_1$ are evaluated at $r=|x|$.
On $\R^N\setminus\{0\}$ we have
\[
 Au_1=Pv_1-\frac{N-1}{r^2}u_1,\qquad
 Av_1=Qu_1-\frac{N-1}{r^2}v_1 .
\]
Integration by parts gives
\[
 2\int v_1 F A(u_1 F)
 =\int (v_1Au_1+u_1Av_1)F^2+2\int u_1v_1|\nabla F|^2 .
\]
Indeed, by \eqref{eq:origin}, $u_1$ and $v_1$ vanish linearly at zero, $\phi(0)=0$,
and $F=O(1)$, $|\nabla F|=O(r^{-1})$. The boundary terms on
$|x|=\epsilon$ are therefore $O(\epsilon^N)$.
Completing the square yields
\begin{equation}\label{eq:nonradial-square}
 \cJ''(U)[\phi,\phi]=
 \int\frac{|A\phi-Pv_1F|^2}{P}
 +2\int u_1v_1\left(|\nabla F|^2-\frac{N-1}{r^2}F^2\right).
\end{equation}
For $N\ge2$ the zero mean of $F(r,\cdot)$ gives
\[
 \int_{\mathbb S^{N-1}}|\nabla_{\mathbb S^{N-1}}F|^2
 \ge (N-1)\int_{\mathbb S^{N-1}}F^2 .
\]
Thus the second term is nonnegative on every annulus. Equality
requires $\partial_r F=0$ and $F(r,\cdot)$ to lie in the eigenspace
of $-\Delta_{\mathbb S^{N-1}}$ for $N-1$. For $N=1$ the second term is
$2\int u_1v_1|F'|^2$.

Subtracting spherical averages from smooth compactly supported
approximations gives density in the subspace of zero mean.
The form is thus nonnegative there. If it vanishes, restrict the
right side of \eqref{eq:nonradial-square} for the approximations to
any fixed annulus. The restricted expression lies between zero and
the full form and converges by local $H^2$ convergence. It must vanish
for the limit. Hence $F$ is a linear combination of $x_j/r$ for
$N\ge2$, and is a multiple of $\operatorname{sgn}x$ for $N=1$ by
oddness. In either case $\phi$ is a linear combination of
$\partial_jU$.

This proves the index and kernel assertions on $\cD$. Compactness
of $\cB^*\cB$ separates the rest of the spectrum of the representing
operator from zero, giving \eqref{eq:reduced-coercivity}.
The negative direction and the kernel belong to $W^{2,r_p}$, and
testing against this dense subspace determines the extended form.
This proves both assertions on $W^{2,r_p}$ as well.
\end{proof}

For $p<1$ one cannot replace $\|\phi\|_{\cD}$ in
\eqref{eq:reduced-coercivity} by $\|A\phi\|_{r_p}$. For a fixed
nonzero test function $\chi$, the translates $\phi_y=\chi(\cdot-y)$
satisfy $\|A\phi_y\|_{r_p}=\|A\chi\|_{r_p}$ and
$\|\phi_y\|_{\cD}\to0$ as $|y|\to\infty$ since $P^{-1}\to0$.
Their $\cD$ projections
onto the span of $U$ and its first derivatives tend to zero also in
$W^{2,r_p}$ by finite dimensionality. Subtracting the projections
gives the same obstruction under \eqref{eq:reduced-tangent}.

\subsection{The fourth-order equation}

\begin{proof}[Proof of Corollary~\ref{cor:fourth}]
For $p=1$, condition \eqref{eq:range} gives precisely the stated range
of $q$. The reduced functional is
\[
 \cJ(u)=\frac12\int |Au|^2-\frac1{q+1}\int |u|^{q+1},
 \qquad u\in H^2 .
\]
By the Sobolev embedding and density, its critical points are exactly
the $H^2$ distributional solutions of $A^2u=F_q(u)$. The correspondence
in Proposition~\ref{prop:ground} takes $u$ to $(u,Au)$ and preserves
the action. If $u>0$, then $Au=R(u^q)>0$. Theorem~\ref{thm:main}
therefore gives existence, uniqueness up to translations and the
ground-state property, with all nonzero real critical points admitted
in the action comparison.

Suppose $A^2\phi=Q\phi$ in distributions with $\phi$ in $L^2$,
$L^{q+1}$ or $L^\infty$. The boundedness and exponential decay of
$Q$ give $Q\phi\in L^2$ in all three cases. Inverting $A^2$ on
tempered distributions yields $\phi=R^2(Q\phi)\in H^4$. Thus
$(\phi,A\phi)$ belongs to the $L^2\times L^2$ kernel in
Theorem~\ref{thm:main}. Conversely, differentiation of
\eqref{eq:fourth} gives the scalar linearized equation for each
$\partial_jU$, and the same argument gives $H^4$ regularity.
\end{proof}

The centered solution is also isolated among all real radial $H^2$
solutions of $A^2u=F_q(u)$. On $H^2_{\mathrm{rad}}$ the gradient of
the restricted functional with respect to $\ip{\cdot}{\cdot}_{\cD}$
is $C^1$. Its derivative at $U$ is invertible by
Proposition~\ref{prop:reduced-index}, since $U$ is an eigenvector
with eigenvalue $1-q<0$ and the form is coercive on its radial
orthogonal complement. The inverse function theorem gives isolation
without imposing a sign condition on nearby solutions.

\section*{Acknowledgements}
This work was supported by the National Natural Science Foundation of China
(Grant No.~12271539).

\section*{Declaration of AI-assisted tools}

This paper was written by the authors and was not generated by artificial intelligence. During its preparation, the authors used AI tools as auxiliary aids for exploratory discussions, literature searches, and language editing. The authors take full responsibility for the mathematical validation, the final proof choices, and the final text.

\end{document}